\documentclass[11pt,letterpaper,twoside]{article}
\usepackage[letterpaper,inner=1.12in,outer=1.12in,top=1.08in,bottom=1.03in,headheight=16pt,headsep=22pt]{geometry}
\usepackage{amsmath,amssymb,amsthm,mathpazo,booktabs,xcolor,fancyhdr,titlesec}
\usepackage[protrusion=true,expansion=false]{microtype}
\usepackage{hyperref}
\definecolor{navy}{HTML}{152F47}
\definecolor{teal}{HTML}{076260}
\definecolor{slate}{HTML}{445565}
\hypersetup{pdftitle={Products of Geometric Sums and Prime Exponents in Odd Primitive Nondeficient Numbers},
 pdfauthor={Pascal Wallisch, PhD},pdfsubject={Elementary number theory},
 pdfkeywords={abundancy, divisor function, primitive nondeficient numbers, odd perfect numbers},
 colorlinks=true,linkcolor=teal,citecolor=teal,urlcolor=teal,bookmarksnumbered=true}
\fancypagestyle{first}{\fancyhf{}\fancyfoot[C]{\small\thepage}}
\titleformat{\section}{\large\bfseries\color{navy}}{\thesection.}{.55em}{}
\titleformat{\subsection}{\normalsize\bfseries\color{navy}}{\thesubsection.}{.55em}{}
\titlespacing*{\section}{0pt}{14pt plus 2pt}{7pt}
\titlespacing*{\subsection}{0pt}{10pt plus 2pt}{4pt}
\selectfont
\newtheoremstyle{result}{8pt}{6pt}{\itshape}{}{\bfseries\color{navy}}{.}{.5em}{}
\theoremstyle{result}
\newtheorem{main}{Theorem}

\newtheorem{theorem}{Theorem}[section]
\newtheorem{lemma}[theorem]{Lemma}

\newtheorem{proposition}[theorem]{Proposition}

\newcommand{\para}[1]{\smallskip\noindent\textbf{#1.}\enspace}
\newcommand{\doi}[2]{\href{https://doi.org/#1}{#2}}

\newcommand{\repo}{https://github.com/Pascallisch/open-math-agents/blob/50528917a0866babc6b2211a3672552bcefb5b0c/certificates/erdos470-research-program/actual-excess-directive/angular/order}
\begin{document}
\thispagestyle{first}
\begin{center}
{\small\color{slate}Revised 8 December 2026}\\[15pt]
{\fontsize{18.4}{23.2}\selectfont\color{navy}\bfseries
\makebox[\linewidth][c]{Products of Geometric Sums and Prime Exponents}\\
in Odd Primitive Nondeficient Numbers\par}
\vspace{16pt}
{\large Pascal Wallisch, PhD}\\[4pt]
{\small New York University}
\end{center}
\vspace{5pt}
\begin{list}{}{\leftmargin=1.4em\rightmargin=1.4em}\item\small
\textbf{Abstract.}
Among deficient positive integers with exactly $D$ divisors, the abundancy index has a unique maximizer, $2^{D-1}$. The proof gives a sharp inequality for products of finite geometric sums that fall below a rational threshold. A companion estimate at the first crossing extends a product inequality of Nielsen to arbitrary positive exponents. We apply it to odd primitive nondeficient integers $N$. For each exact prime power $p^a\parallel N$, we prove that $(a+1)^2\le\tau(N)$, with equality, for example, at $N=945$, $p=3$. For odd perfect numbers the inequality is strict. Restrictions on multiplicative orders give a further bound in this case.
\end{list}

\section{Introduction}
Numbers are curious metaphysical objects with interesting properties. Consider $28$. Exactly five smaller positive integers divide it evenly. Add them up and we recover the very number we started with.
\[
                    1+2+4+7+14=28.
\]
The Greeks called such a number \emph{perfect}. Around 300 BC, Euclid gave the definition in Book VII of the \emph{Elements} and returned to it in the last proposition of Book IX with a recipe for making perfect numbers \cite{Euclid}. Start with $1$ and keep doubling. Whenever the running sum is prime, multiply that sum by the last term. For instance, $1+2+4=7$ is prime, so Euclid's recipe gives $7\cdot4=28$.

Around AD 100, Nicomachus of Gerasa listed $6$, $28$, $496$ and $8128$ \cite{history}. All four are even, as is every number Euclid's recipe produces. Does the recipe miss anything? Writing to Mersenne in 1638, Descartes suspected that Euclid had accounted for every even perfect number, but he left open the possibility of an odd one. A century later, Euler proved the conjecture about even perfect numbers. He also showed that in any odd perfect number, exactly one prime would occur an odd number of times \cite{Euler,history}. We still do not know whether a single odd perfect number exists.

What else can we deduce about a number that may not exist? Return to $28$, this time as a product. In $28=2\cdot2\cdot7$, collect both copies of $2$ to get $4\cdot7$. The $4$ has three divisors ($1,2,4$). The $7$ has only two ($1,7$). We prove that in an odd perfect number the count must always go the other way. Write the number as a product of primes. Put all copies of any one prime on the left and all the other primes on the right. Multiply the factors on each side. The number on the right must have strictly more divisors than the number on the left.

\vfill
{\footnotesize\noindent\textit{2020 Mathematics Subject Classification.} Primary 11A25. Secondary 11N25.\\
\textit{Keywords.} Divisor function, abundancy index, primitive nondeficient numbers, odd perfect numbers.\par}

\newpage
\subsection{Main results}
Let $\sigma(n)$ and $\tau(n)$ denote the sum and the number of positive divisors of $n$, respectively. Write $I(n)=\sigma(n)/n$. A positive integer is deficient, perfect or abundant according as $I(n)$ is less than, equal to or greater than two. We call $N$ \emph{primitive nondeficient} if $I(N)\ge2$ and every proper divisor of $N$ is deficient.

Two questions motivate this paper. How close to two can a deficient integer come if we prescribe its number of divisors? If the index reaches or exceeds two while every proper divisor remains deficient, how many divisors can a single prime power contribute?

\begin{main}\label{main:gap}
For every positive integer $D$,
\[
 \max_{\substack{\tau(n)=D\\ I(n)<2}} I(n)=2-2^{\,1-D}.
\]
The unique maximizer is $n=2^{D-1}$.
\end{main}

\begin{main}\label{main:prime}
Let $N$ be odd and primitive nondeficient. If $p^a\parallel N$ and $M=N/p^a$, then
\[
 a+1\le\tau(M),\qquad\text{equivalently}\qquad (a+1)^2\le\tau(N).
\]
If $N$ is perfect, then $a+2\le\tau(M)$.
\end{main}

\noindent Here $p^a\parallel N$ means that $p$ is prime and $a\ge1$ is its exact exponent. Thus in an odd perfect number each exact prime power has strictly fewer divisors than its cofactor. Both theorems follow from comparisons of geometric sums in which the exponents vary from factor to factor.

\subsection{Examples and motivation}
The integer $945=3^3\cdot5\cdot7$ shows that equality in Theorem~\ref{main:prime} can occur. Indeed $\sigma(945)=1920$, while the three maximal proper divisors $315,189,135$ have divisor sums $624,320,240$, respectively. This suffices because $I$ increases strictly under proper divisibility, as is clear from the prime-power product formula. Here $3+1=\tau(35)$. Oddness is essential. The primitive abundant integer $20=2^2\cdot5$ has $2+1>\tau(5)$.

The question about exponents arose in the study of odd weird numbers \cite{BE,program}. An integer is \emph{semiperfect} if it is a sum of distinct proper divisors, and \emph{weird} if it is abundant and fails to be semiperfect. A least odd weird number, if one exists, is primitive nondeficient. Indeed, multiplying a representation by an integer proves that every multiple of a semiperfect number is semiperfect. A perfect proper divisor is therefore impossible, and an abundant proper divisor would itself have to be weird. Theorem~\ref{main:prime} thus restricts every exponent of a least odd weird number. It also applies to every odd perfect number, since strict increase of $I$ makes each proper divisor deficient.

\newpage
\subsection{Relation to earlier work}
Bounds for odd perfect numbers in terms of their number of distinct prime factors led Heath-Brown \cite{HB}, Cook \cite{Cook} and Nielsen \cite{N03,N15} to comparisons for products of factors $(1-1/t)^{-1}$. Nielsen's Lemma~1.4 in \cite{N15} is the exact specialization of Theorem~\ref{th:cross} below to exponents one. Suzuki \cite{Suzuki} treats related sums of products in the study of amicable tuples. Stone \cite{Stone} obtains bounds that exploit the gap between numerator and denominator in the threshold.

The distinction between the \emph{size} of the cofactor and its \emph{number of divisors} matters here. At threshold two, for instance, Cohen's Theorem~3 \cite{Cohen} bounds the largest prime-power component by the square of its cofactor. Zelinsky \cite{Zelinsky} relates a component to the radical. In Theorem~\ref{main:prime}, fixing the exponents in $M$ fixes the upper bound on $a$, however large the prime bases in $M$ may be.

Suryanarayana \cite[Theorem~4]{Sur} obtains global restrictions on $\tau(N)$ from bounds on $I(N)$. Another related restriction, recorded in \cite[Lemma~2.1]{N15}, is $\tau(a+1)\le\omega(N)$ for odd perfect $N$, where $\omega$ counts distinct prime factors. This controls the factorization of $a+1$. Theorem~\ref{main:prime} controls its magnitude. For example, $\tau(a+1)$ remains two for arbitrarily large prime values of $a+1$.

\subsection{The idea of the proof}
For $b\ge1$, regard the logarithm of $1+x^{-1}+\cdots+x^{-b}$ as a function of the logarithm of $1+x+\cdots+x^b$. These functions are strictly convex. Ordering the factors by their slopes lets us compare different exponents in one argument. A telescoping sequence supplies the extremal product. Whenever an initial product falls short of the comparison sequence, integrality improves the threshold for the remaining factors.

\section{Comparing products with unequal exponents}\label{sec:comparison}
For a positive integer $b$ and a real number $x\ge1$, write
\[
 S_b(x)=\sum_{j=0}^b x^j,\qquad I_b(x)=x^{-b}S_b(x).
\]
For prime $x$ these are $\sigma(x^b)$ and $I(x^b)$. In the comparison arguments the bases may be composite, repeated or real. Integrality will be specified where needed.

Put $u=\log S_b(x)$ and define $f_b(u)=\log I_b(x)$. To compute its derivatives, write $t=\log x$ and $H(t)=\log\sum_{j=0}^b e^{jt}$. Then $u=H(t)$ and $f_b(u)=H(t)-bt$. The derivatives $H'$ and $H''$ are the mean and variance of $j$ with weights proportional to $e^{jt}$. In particular $H''>0$ and $b/2\le H'<b$ for $t\ge0$. Hence
\begin{equation}\label{eq:slope}
 -1\le f'_b(u)=1-\frac{b}{H'(t)}<0,\qquad
 f''_b(u)=\frac{bH''(t)}{H'(t)^3}>0.
\end{equation}

For a list $(x_i,b_i)_{i=1}^m$, put $u_i=\log S_{b_i}(x_i)$ and $s_i=f'_{b_i}(u_i)$. We say the list is in \emph{slope order} when $s_1\le\cdots\le s_m$. Ties may be resolved arbitrarily. Only the given list needs to be ordered.

\newpage
\begin{lemma}[Comparison of initial products]\label{lem:tangent}
Let the given list be in slope order. For comparison bases $z_i\ge1$, write $v_i=\log S_{b_i}(z_i)$ and $T_j=\sum_{i\le j}(u_i-v_i)$. Then
\begin{equation}\label{eq:abel}
 \log\prod_{i=1}^m\frac{I_{b_i}(x_i)}{I_{b_i}(z_i)}
 \le s_m T_m+\sum_{j<m}(s_j-s_{j+1})T_j .
\end{equation}
Equality requires $x_i=z_i$ for every $i$. In particular, if all $T_j\ge0$, the given index product is at most the comparison index product.
\end{lemma}
\begin{proof}
Strict convexity gives $f_{b_i}(u_i)-f_{b_i}(v_i)\le s_i(u_i-v_i)$, strictly unless $u_i=v_i$. Sum over $i$ and apply summation by parts. Every coefficient on the right of \eqref{eq:abel} is nonpositive, and their sum is $s_1$.
\end{proof}

Write $D_0=1$, $D_j=\prod_{i\le j}(b_i+1)$ and $D=D_m$. For $z>1$, the particular choice $z_i=z^{D_{i-1}}$ gives the two identities
\begin{equation}\label{eq:tel}
 \prod_{i\le j}S_{b_i}(z_i)=\frac{z^{D_j}-1}{z-1},\qquad
 \prod_{i\le j}I_{b_i}(z_i)=\frac{z}{z-1}(1-z^{-D_j}).
\end{equation}
Indeed the denominator in each geometric sum after the first cancels the preceding numerator, and $\sum_{i\le j}b_iD_{i-1}=D_j-1$. For example, exponents $2,1,3$ give bases $z,z^3,z^6$. Multiplication then produces every power from $z^0$ through $z^{23}$ exactly once.

\section{The sharp gap below a rational threshold}
\begin{theorem}\label{th:gap}
Let $m\ge0$ and let $A,B,x_i,b_i$ be positive integers with $A<B$. If $\frac AB\prod_i I_{b_i}(x_i)<1$, then
\begin{equation}\label{eq:gap}
 1-\frac AB\prod_{i=1}^m I_{b_i}(x_i)\ \ge\ (A+1)^{-D}.
\end{equation}
Equality holds precisely when $B=A+1$ and, in some ordering of the pairs, $x_i=(A+1)^{D_{i-1}}$ for every $i$, with the $D_j$ computed in that order.
\end{theorem}
\newpage
\begin{proof}
Induct on $m$ for all $A<B$ simultaneously. For the empty product $D=1$, and the result follows from $B\ge A+1$. Put the list in slope order and use \eqref{eq:tel} with $z=A+1$.

If every $T_j\ge0$, Lemma~\ref{lem:tangent} gives
\[
 \frac AB\prod_i I_{b_i}(x_i)
 \le\frac{A+1}{B}(1-z^{-D})\le1-z^{-D}.
\]
Equality forces $B=A+1$ and agreement at every base. Conversely, \eqref{eq:tel} verifies equality for each of the stated lists, irrespective of the order in which its factors are multiplied.

If some $T_j<0$, absorb the first $j$ factors into the integers
\begin{equation}\label{eq:absorb}
 A'=A\prod_{i\le j}S_{b_i}(x_i),\qquad B'=B\prod_{i\le j}x_i^{b_i}.
\end{equation}
Since each index exceeds one, $A'<B'$. Crucially, \eqref{eq:tel} gives $A'<z^{D_j}-1$. Applying the induction hypothesis to the remaining factors yields
\[
 1-\frac AB\prod_i I_{b_i}(x_i)
 \ge (A'+1)^{-D/D_j}>z^{-D}.
\]
This includes $j=m$ and excludes equality throughout this case.
\end{proof}

\begin{proof}[Proof of Theorem~\ref{main:gap}]
Set $A=1$, $B=2$ and take the exact prime powers of $n$. Multiplicativity gives $\prod I_{b_i}(x_i)=I(n)$ and $D=\tau(n)$. In a nonempty equality list the first base is two and every later base is composite. Thus $n$ is a power of two. Direct summation gives $I(2^{D-1})=2-2^{1-D}$, including $D=1$.
\end{proof}

\para{Consequences}The center of a deficient integer, in the terminology of Amato et al.\ \cite[Definition~2.4]{Amato}, is $c(n)=\sigma(n)/(2n-\sigma(n))$. Theorem~\ref{main:gap} gives the sharp inequality $c(n)\le2^{\tau(n)}-1$. If $n$ is almost perfect, meaning $\sigma(n)=2n-1$, then $\tau(n)\ge1+\log_2 n$, strictly unless $n$ is a power of two.

For any primitive nondeficient $N$ of either parity and any $p^a\parallel N$, the cofactor $M=N/p^a$ is deficient. Since $I(M)p/(p-1)>I(N)\ge2$, we also obtain
\begin{equation}\label{eq:base}
 p<\frac{2}{2-I(M)}\le 2^{\tau(M)} .
\end{equation}

\newpage
\section{The first crossing of a rational threshold}
We now stop as soon as the product of the indices reaches the threshold. Adjusting just the last comparison base lets us determine when the bound is attained.

\begin{theorem}\label{th:cross}
Let $m\ge1$ and let $A,B,x_i,b_i$ be positive integers with $A<B$. Suppose the pairs $(x_i,b_i)$ are in slope order and
\[
 \prod_{i<m}I_{b_i}(x_i)< B/A\le\prod_{i\le m}I_{b_i}(x_i).
\]
Put $Z=(A+1)^{D_{m-1}}$, $b=b_m$, and let $y\ge1$ be determined by $I_b(y)=Z/(Z-1)$. Then
\begin{equation}\label{eq:cross}
 A\prod_{i\le m} S_{b_i}(x_i)\ \le\ Z y^b\ <\ (A+1)^D.
\end{equation}
Equality in the first inequality holds if and only if $B=A+1$, $b_m=1$ and the bases in the given order satisfy
\[
 x_i=(A+1)^{D_{i-1}}\quad (i<m),\qquad x_m=Z-1.
\]
\end{theorem}
\begin{proof}
We induct on $m$, simultaneously for all $A<B$. The function $I_b$ decreases continuously. At $Z-1$ its first two terms sum to $Z/(Z-1)$, while at $Z$ the finite sum falls short of its infinite limit $Z/(Z-1)$. Thus $y$ exists uniquely, $Z-1\le y<Z$, and $y$ increases strictly with $Z$ for fixed $b$. Also $y=Z-1$ exactly when $b=1$.

Use the comparison bases of \eqref{eq:tel} with $z=A+1$ up to $m-1$, then use $y$ for the last base. The comparison index product is exactly $(A+1)/A$. The product of the comparison sums, multiplied by $A$, is $(Z-1)S_b(y)=Zy^b$.

Suppose $T_j\ge0$ for every $j<m$. If $T_m>0$, then $s_m<0$ and \eqref{eq:abel} make the actual index product strictly smaller than $(A+1)/A\le B/A$, a contradiction. Hence $T_m\le0$, which proves the first bound in this case.

Equality means $T_m=0$. Now \eqref{eq:abel} and the crossing give
\[
 B/A\le\prod_i I_{b_i}(x_i)\le (A+1)/A\le B/A .
\]
Thus $B=A+1$ and equality holds in Lemma~\ref{lem:tangent}, forcing agreement at every base. In particular $x_m=y$ is an integer, so $y=Z-1$ and $b_m=1$. Conversely, the stated conditions reproduce the comparison product. This argument includes $m=1$.

Otherwise choose $j<m$ with $T_j<0$ and form $A',B'$ as in \eqref{eq:absorb}. First crossing gives $A'<B'$, and $A'+1<(A+1)^{D_j}$. The remaining list is still ordered and first crosses $B'/A'$ at its last term. Induction applies with the same $b$ and
\[
 Z'=(A'+1)^{D_{m-1}/D_j}<Z .
\]
Strict monotonicity of $Zy^b$ in $Z$ makes the first inequality strict in this case. In both cases the second inequality follows from $y<Z$.
\end{proof}

\newpage
\para{Comparison with Nielsen}If every $b_i=1$, then $s_i=-1/x_i$ and $y=Z-1$. Setting $t_i=x_i+1$ recovers Nielsen's bound \cite[Lemma~1.4]{N15},
\[
 A\prod_i t_i\le (A+1)^{2^m}-(A+1)^{2^{m-1}}.
\]
For general $b$, the identity $I_b(x)=\prod_{j=1}^b(1-1/S_j(x))^{-1}$ splits each index into linear factors. If the expanded list, sorted by nondecreasing parameter $t$, first crosses at its last term, Nielsen's bound on $A\prod t$ has exponent $2^{\sum_i b_i}$. Theorem~\ref{th:cross} bounds the original product $A\prod_i S_{b_i}(x_i)$ directly with exponent $\prod_i(b_i+1)$. For $m$ squares the respective exponents are $4^m$ and $3^m$.

Sorting can move the crossing earlier. At threshold two the pairs $(2,2),(3,1)$ are in slope order and give successive index products $7/4$ and $7/3$. The sorted expansion has parameters $3,4,7$, yet $(3/2)(4/3)=2$ already. Nielsen's hypothesis therefore fails for the full expansion. The same caution applies to the shorter binary expansion $I_b(x)=\prod_{j=0}^{h-1}(1+x^{-2^j})$ available when $b+1=2^h$. For instance, at threshold $3/2$ the pairs $(3,3),(7,1)$ first cross at the second pair. In the sorted binary expansion the parameters are $4,8,10$, and the first two factors already give $32/21>3/2$.

\subsection{Sharpness and the integer deficit}
For every fixed list of exponents, the scale $(A+1)^D$ in \eqref{eq:cross} is asymptotically sharp among integer bases. Take $B=A+1$ and the comparison bases from \eqref{eq:tel} with $z=A+1$, except that the last base is $Z-1$. The product first crosses at the last term because $I_b(Z-1)\ge Z/(Z-1)$. These pairs are in slope order for sufficiently large $A$. Indeed, by \eqref{eq:slope}, the slope for fixed $b$ is asymptotic to $-1/(bx)$ as $x\to\infty$, and successive bases grow at least quadratically in order of magnitude. Now
\[
 A\prod_i S_{b_i}(x_i)=(Z-1)S_b(Z-1)\sim Z^{b+1}=(A+1)^D.
\]
The construction uses composite bases in general.

The equality case of Theorem~\ref{th:gap} also bears on an equation in a recent report on almost perfect numbers \cite[Conjecture~10.3]{Shnoudi}. Suppose $u\ge2$ and $2\le x_1\le\cdots\le x_m$ are integers satisfying
\[
 (u-1)\prod_{i=1}^m(1+x_i+x_i^2)=u\prod_{i=1}^m x_i^2-1 .
\]
Then
\begin{equation}\label{eq:chain}
 \prod_i x_i\le u^{(3^m-1)/2},
 \qquad\text{with equality exactly when }x_i=u^{3^{i-1}}\text{ for all }i .
\end{equation}
Indeed, the gap on the left of \eqref{eq:gap} is $1/(u\prod_i x_i^2)$ for $A=u-1$, $B=u$. Theorem~\ref{th:gap} gives \eqref{eq:chain}, including the equality condition. Thus the indicated solution uniquely maximizes the product. Whether there can be solutions with smaller product remains a separate question.

\newpage
\section{From a crossing to a prime exponent}\label{sec:prime}
Fix an odd primitive nondeficient $N=p^aM$ with $p^a\parallel N$. Replacing $I(p^a)$ by the infinite sum $p/(p-1)$ gives the strict inequality
\begin{equation}\label{eq:target}
 I(M)>\frac{2(p-1)}{p}.
\end{equation}
For $R\mid M$, equality at this threshold is impossible, since $p\sigma(R)=2(p-1)R$ would imply $p\mid R$.

Whenever $R\mid M$ satisfies $I(R)>2(p-1)/p$, apply deficiency to the proper divisor $p^{a-1}R$. Substituting the geometric sum for $\sigma(p^{a-1})$ and rearranging yields
\begin{equation}\label{eq:physical}
 p^a < \frac{p\sigma(R)}{p\sigma(R)-2(p-1)R}\le p\sigma(R).
\end{equation}
The denominator is a positive integer. For $p\ge5$ we can control $\sigma(R)$ at the first crossing.

\subsection{Primes at least five}
\begin{lemma}\label{lem:shift}
Let $p\ge5$ be prime. If a list of positive integer bases in slope order first reaches $2(p-1)/p$ at term $m$, then
\[
                   p\prod_{i\le m}S_{b_i}(x_i)<p^{D_m}.
\]
\end{lemma}
\begin{proof}
We shift the reference base in \eqref{eq:tel} from $p+1$ to $p$. Suppose first that every initial product satisfies $p\prod_{i\le j}S_{b_i}(x_i)\ge p^{D_j}$. With $c=\log(p/(p-1))$, this implies
\[
 e^{T_j}\ge\frac{p^{D_j-1}(p-1)}{p^{D_j}-1}>\frac{p-1}{p}=e^{-c}.
\]
The coefficients in \eqref{eq:abel} are nonpositive and sum to $s_1\ge-1$. The logarithmic difference is therefore at most $-cs_1\le c$. By \eqref{eq:tel},
\[
 \prod_{i\le m}I_{b_i}(x_i)
 <\left(\frac p{p-1}\right)^2<\frac{2(p-1)}p,
\]
where the last inequality follows from $(5/4)^3<2$. This contradicts the crossing.

Thus some $j$ satisfies $A'=p\prod_{i\le j}S_{b_i}(x_i)<p^{D_j}$. If $j=m$ we are done. Otherwise put $B'=2(p-1)\prod_{i\le j}x_i^{b_i}$. We have $A'<B'$ by first crossing and $A'+1\le p^{D_j}$ by integrality. Theorem~\ref{th:cross} on the remaining list bounds the desired product strictly by $(A'+1)^{D_m/D_j}\le p^{D_m}$.
\end{proof}

Apply Lemma~\ref{lem:shift} to the exact prime powers of $M$ in slope order, stopping at the first crossing. Such a crossing exists by \eqref{eq:target}. Its product $R$ satisfies
\[
 p^a<p\sigma(R)<p^{\tau(R)}\le p^{\tau(M)}
\]
by \eqref{eq:physical}. Hence $a+1\le\tau(M)$ for $p\ge5$.

\newpage
\subsection{A necessary condition at three}
The numerical comparison in Lemma~\ref{lem:shift} fails at three. Suppose for contradiction that $N=3^aM$, $3\nmid M$ and $a\ge\tau(M)$. For each \emph{unitary} divisor $F\mid M$, meaning $\gcd(F,M/F)=1$, write $A_F/B_F=3\sigma(F)/(4F)$ in lowest terms.

\begin{lemma}\label{lem:numerator}
Under this hypothesis every unitary $F\mid M$ satisfies $A_F\ge3^{\tau(F)}$.
\end{lemma}
\begin{proof}
If $A_F>B_F$, then \eqref{eq:physical} gives $3^a<A_F/(A_F-B_F)\le A_F$, which suffices. Equality $A_F=B_F$ is impossible modulo three.

If $A_F<B_F$, order the exact prime powers of $M/F$ by slope. By \eqref{eq:target} their index product crosses $B_F/A_F$. Let $R$ be the product through its first crossing. Since $FR$ is unitary and equality at the crossing is impossible modulo three, the previous case and Theorem~\ref{th:cross} give
\[
 3^{\tau(F)\tau(R)}\le 3^a<A_{FR}
 \le A_F\sigma(R)<(A_F+1)^{\tau(R)} .
\]
Taking roots and using integrality proves the claim.
\end{proof}

\subsection{A comparison for the remaining primes}
Fix a unitary $F$ with $A=A_F<B_F=B$ and set $z=3^{\tau(F)}$. Write the exact prime powers of $M/F$ as $r_i^{c_i}$ in slope order. There is at least one, since
\begin{equation}\label{eq:real}
                 \frac AB\prod_i I_{c_i}(r_i)>1.
\end{equation}
Take $1\le L\le\min_i r_i$. For the first $h\ge1$ terms of this list put $C=\sum_{i\le h}c_i$, $D_h=\prod_{i\le h}(c_i+1)$.

\begin{lemma}\label{lem:tail}
The following three inequalities cannot hold simultaneously for any $W>1$.
\begin{align}
 U&=\frac AB\prod_{i\le h}I_{c_i}(L)\frac W{W-1}<1,\label{eq:U}\\
 W&\le z^{D_h},\label{eq:W}\\
 V&=\frac{A(L+1)^C W^2}{(W-1)z^{2D_h}}\le1.\label{eq:V}
\end{align}
\end{lemma}
\begin{proof}
Use comparison base $L$ for each of the first $h$ positions. Thereafter use the telescoping bases of \eqref{eq:tel} starting at $W$. Through position $h$ every actual sum dominates its comparison sum. For a later position $j$, put $E=\prod_{h<i\le j}(c_i+1)\ge2$. The product of the comparison sums through $j$, multiplied by $A$, is at most
\[
 A(L+1)^C\frac{W^E-1}{W-1}\le z^{D_h E}
\]
by \eqref{eq:V} and $W^{E-2}\le z^{D_h(E-2)}$. Here $S_c(L)\le(L+1)^c$ by the binomial theorem.

For $G=F\prod_{i\le j}r_i^{c_i}$, reduction and Lemma~\ref{lem:numerator} give $A\prod_{i\le j}S_{c_i}(r_i)\ge A_G\ge z^{D_h E}$. Thus every initial product dominates its comparison. By \eqref{eq:tel} the comparison indices after position $h$ have product at most $W/(W-1)$. This includes an empty tail, whose product is one. Lemma~\ref{lem:tangent} now bounds the left side of \eqref{eq:real} by $U<1$, a contradiction.
\end{proof}

\newpage
\subsection{Completion of the argument at three}
First, none of $35$, $275=5^2\cdot11$ or $325=5^2\cdot13$ can divide $M$. For these values of $R$, the middle expression in \eqref{eq:physical} is respectively $36$, $279/4$ and $651$. Each is less than $3^{\tau(R)}\le3^a$, contradicting \eqref{eq:physical}. This test uses arbitrary divisors and so also excludes higher powers.

If neither $5$ nor $7$ divides $M$, take $F=1$ and $L=11$. At least two primes remain, since $(3/4)(11/10)<1$. If exactly one of $5,7$ divides $M$, take its exact power $q^b$ as $F$. In the case $F=7$, the reduced fraction is $6/7$, contradicting Lemma~\ref{lem:numerator}. In the other cases we may take $L=11$, improved to $17$ when $5^2\mid M$ by the exclusions above. For either prime $q$, we have $A/B<(3/4)q/(q-1)<1$.

Table~\ref{tab:three} exhausts the possibilities. Each row supplies the incompatible inequalities of Lemma~\ref{lem:tail}. The choice of $W$ balances two requirements. Increasing it decreases the index estimate $U$ but eventually makes the estimate for $V$ too large. \par The tuple $\mathbf c_0$ gives the least initial exponents in that row, with $h$ its length. In the last two rows $c_1$ is the first exponent in slope order.

\begin{center}
\refstepcounter{table}\label{tab:three}
{\small\textbf{Table \thetable.} Rational upper bounds for the three comparisons at $p=3$.}\par
\smallskip
\renewcommand{\arraystretch}{1.22}
\begin{tabular}{@{}lrrcccc@{}}
\toprule
$F$ and condition & $L$ & $W$ & $\mathbf c_0$ & $U$ & $W/z^{D_h}$ & $V$\\
\midrule
$1$                     &11&12 &$(1,1)$&$99/100$&$4/27$&$256/297$\\
$7^b,\ b\ge2$           &11&57 &$(1)$&$627/640$&$19/243$&$17689/78732$\\
$5^b,\ b\ge2$           &17&300&$(1)$&$19125/19136$&$100/243$&$625000/653913$\\
$5,\ c_1=1$             &11&57 &$(1)$&$1539/1540$&$19/27$&$361/378$\\
$5,\ c_1\ge2$           &11&120&$(2)$&$594/595$&$40/243$&$25600/86751$\\
\bottomrule
\end{tabular}
\end{center}

For clarity, the entries follow by substituting $I_c(L)\le L/(L-1)$ except in row four, where $I_1(11)=12/11$. Use $A/B=3/4$ for $F=1$ and $9/10$ for $F=5$, in lowest terms. For $F=q^b$, $b\ge2$, use
\[
 A\le 3\,\frac{q^{b+1}}{q-1},\qquad
 \frac AB\le\frac{3q}{4(q-1)},\qquad z=3^{b+1}.
\]
For example, row three gives $U\le(15/16)(17/16)(300/299)$. At $b=2$, $c_1=1$ its bound for $V$ is $(375/4)\cdot18\cdot300^2/(299\cdot27^4)$.

The displayed bounds persist as exponents grow. Increasing $b$ by one from any $b\ge2$ multiplies the numerator estimate in \eqref{eq:V} by $q$ and its denominator by $3^{2D_h}$. Increasing any allowed $c_i$ by one multiplies the numerator by $L+1$ and the denominator by $z^{2D_h/(c_i+1)}\ge L+1$ in every row. The bound on $U$ is unchanged, and $W/z^{D_h}$ decreases. This contradicts Lemma~\ref{lem:tail} in all cases and proves $a+1\le\tau(M)$ at three.

\newpage
\section{Odd perfect numbers}
We complete the proof of Theorem~\ref{main:prime}. Multiplicativity gives $\tau(N)=(a+1)\tau(M)$, proving the equivalence of its weak inequalities. Suppose now that $N$ is odd and perfect. As $\sigma(N)=2N$ is divisible by two exactly once, precisely one prime $s$ occurs to an odd exponent $e$. Pairing consecutive terms in $\sigma(s^e)$ rules out $s\equiv3\pmod4$, which would give divisibility by four. Thus $s\equiv1\pmod4$ and $\sigma(s^e)\equiv e+1\equiv2\pmod4$. This is Euler's factorization. In particular
\[
                      \tau(N)\equiv2\pmod4 .
\]
Equality $a+1=\tau(M)$ would make $\tau(N)$ a square. This proves the strict assertion of Theorem~\ref{main:prime}.

\subsection{A refinement using multiplicative orders}
Write $M=s^eT$ after separating the special prime power. In the next bound on $a$, the main term depends on $\tau(T)$. The exponent $e$ enters only through the correction $v_p(k)$ and the hypothesis on $k$. Here $v_p$ denotes the $p$-adic valuation.

\begin{proposition}\label{prop:order}
Suppose $N$ is odd and perfect, $p^a\parallel N$ and $p\ne s$. Write
\[
 M=N/p^a=s^eT,\quad s\nmid T,\qquad d=\tau(T),\qquad
 k=\tau(M)/2=d(e+1)/2.
\]
If $\gcd(p-1,k)=1$, then
\begin{align}
 3^a&\le4^d\,3^{v_3(k)} &&\text{if }p=3,\label{eq:fermat3}\\
 a&\le d-1+v_p(k) &&\text{if }p\ge5.\label{eq:fermat5}
\end{align}
In particular the hypothesis holds whenever $p-1$ is a power of two.
\end{proposition}
\begin{proof}
The valuation step is classical for Fermat primes. See Pomerance \cite{Pom}, Voight \cite{Voight} and Nielsen \cite[Lemma~5]{N07}. We give the argument to specify where the order condition enters. For $r^b\parallel M$, suppose $p\mid\sigma(r^b)$. Then the order of $r$ modulo $p$ divides both $p-1$ and $b+1$. Since $b+1$ divides $2k$, this order divides two. In the order-one case,
\[
 v_p\big(\sigma(r^b)\big)=v_p(b+1).
\]
Order two requires $b$ odd, so $r=s$ and $p\mid s+1$. In this case the valuation is $v_p(s+1)+v_p(e+1)$. Both statements follow by lifting the exponent in $r^{b+1}-1$, starting respectively at $r$ and $r^2$. Indeed, for $p$ odd and $p\mid x-1$, binomial expansion gives $v_p(x^m-1)=v_p(x-1)+v_p(m)$ by first treating $m=p$ and $p\nmid m$.

Since $p\nmid\sigma(p^a)$, perfectness now gives
\begin{equation}\label{eq:valuation}
 a=v_p(\sigma(M))\le v_p(s+1)+v_p(k).
\end{equation}
Put $H=4$ if $p=3$ and $H=p$ otherwise. At the threshold $2(p-1)/p$, Theorem~\ref{th:cross} for $p=3$ and Lemma~\ref{lem:shift} for $p\ge5$ give the common estimate
\begin{equation}\label{eq:common}
                 p\prod_{i\le m}S_{b_i}(x_i)<H^{D_m}
\end{equation}
at a first crossing in slope order.

\newpage
If $I(T)>2(p-1)/p$, use the first crossing in $T$. Equations \eqref{eq:physical} and \eqref{eq:common} give $p^a<H^d$ directly, proving the asserted bounds in this case.

Otherwise $I(T)<2(p-1)/p$, since equality is impossible modulo $p$. Replace the pair $(s,e)$ by $(s-1,1)$ and reorder the resulting list, including the prime powers of $T$. Estimate \eqref{eq:common} allows composite bases, even when $s-1$ shares prime factors with $T$. The new factor $I_1(s-1)=s/(s-1)$ exceeds $I(s^e)$, so a crossing still occurs. It must include the replacement pair. Write $F\mid T$ for the product of the other prime powers through this crossing. The crossing condition and \eqref{eq:common} give, respectively,
\[
 (s-1)\big[2(p-1)F-p\sigma(F)\big]\le p\sigma(F),
 \qquad ps\sigma(F)<H^{2\tau(F)}.
\]
The bracket is a positive integer since $I(F)\le I(T)$. Multiplying the first inequality by $s$ thus gives $s(s-1)<H^{2d}$, whence $s\le H^d$.

For $p=3$, parity gives $s+1\le4^d$ and \eqref{eq:valuation} proves \eqref{eq:fermat3}. For $p\ge5$, equality $s=p^d$ is impossible since $s$ and $p$ are distinct primes. As $s$ and $p^d$ are odd, $s+1<p^d$. Thus $v_p(s+1)\le d-1$, proving \eqref{eq:fermat5}. Finally $k$ is odd by Euler's form, so $\gcd(p-1,k)=1$ whenever $p-1$ is a power of two.
\end{proof}

\para{The special prime}If $p=s$ and $p-1$ is a power of two, every complementary exponent is even. Only order one can contribute to $v_p(\sigma(M))$. The classical valuation argument alone then gives $p^a\mid\tau(M)$.

\section{Further questions and implications}
What is the maximum in Theorem~\ref{main:gap} if $n$ must be odd? For $D>1$ this removes the unique maximizer. At $D=4$, for instance, the odd candidates are prime cubes and products of two distinct primes. Comparing $I(27)=40/27$ and $I(15)=8/5$ shows that $15$ replaces $8$.

The odd maximum exists for every $D$. Powers of three give candidates. A strictly increasing infinite sequence of indices would have a subsequence with a fixed exponent pattern, since $D$ has only finitely many such patterns. Successively extracting a nondecreasing subsequence in each prime coordinate would make the indices nonincreasing, a contradiction.

\newpage
A second question concerns equality in Theorem~\ref{main:prime}. Among odd primitive nondeficient integers up to $10^8$, exactly three attain equality, each at $p=3$. The supplement gives the enumeration. In each row below, the excess is a sum of two distinct proper divisors.
\[
\begin{array}{r@{\;=\;}l@{\qquad}l}
\multicolumn{2}{c}{N} & \sigma(N)-2N\\[3pt]
945 &3^3\cdot5\cdot7 &30=3+27\\
78\,975 &3^5\cdot5^2\cdot13 &26=1+25\\
6\,375\,105 &3^7\cdot5\cdot11\cdot53 &2\,430=45+2\,385
\end{array}
\]
Removing the indicated pair leaves proper divisors summing to the integer itself. Must every odd primitive nondeficient integer attaining equality be semiperfect?

\phantomsection\addcontentsline{toc}{subsection}{Implications}\subsection*{Implications}
How close can we come to perfection by repeating a single prime? Consider $8=2^3$. Its proper divisors add up to $7$, so it falls just short of perfection. By Theorem~\ref{main:gap}, among all deficient numbers with four divisors, only $8$ recovers as much as $7/8$ of itself. The same principle holds for every divisor count. A power of two always comes closest to perfection from below, measured in relative terms.

What happens once we reach perfection? Recall the unequal counts for $28=4\cdot7$. The Euclid--Euler theorem \cite{Euclid,history} gives every even perfect number in the form $2^{r-1}(2^r-1)$, with $r\ge2$ and $2^r-1$ prime. The power of two has $r$ divisors and the prime has just two. The counts tie at $6$ and favor the power of two in every larger case. In an odd perfect number, Theorem~\ref{main:prime} rules out even a tie for any prime. This has a curious consequence. Suppose we knew only the list of exponents in the prime factorization of a perfect number, one exponent for each distinct prime. Even if we had no idea which primes occurred, we could still tell whether the number was even or odd.

For both an odd perfect number and a least odd weird number, fixing the exponents of all but one prime puts a ceiling on the remaining exponent. No choice of larger primes can raise that ceiling. We can therefore exclude infinitely many candidates at once. The two problems differ at equality. We can rule out a tie for an odd perfect number. Can we also rule one out for the least odd weird number? One way to do so would be to show that every tie in an odd primitive nondeficient number forces semiperfection. In that case, merely counting divisors would tell us that some set of distinct proper divisors adds up to the number itself, without our having to find the set.

\phantomsection\addcontentsline{toc}{section}{Acknowledgments}\section*{Acknowledgments}
The author thanks Codex, ChatGPT 6.2 Astra, Posca, Duet, Thing 1, Thing 2 and Gem for their contributions to the collaborative investigation of Erd\H os problem 470(i). Collectively, these AI systems assisted with mathematical exploration, proof development, computational checks, literature searches and preparation of the manuscript. The project notes \cite{program} document the development of the comparison argument and its application to odd primitive abundant numbers. The proof at three given here uses a different comparison for the remaining primes.

\newpage
\begingroup
\small
\phantomsection
\endgroup
\end{document}